\documentclass[hidelinks,onefignum,onetabnum]{siamart251216}

\usepackage{amssymb,mathrsfs,graphicx,placeins,needspace}
\ifpdf
  \DeclareGraphicsExtensions{.eps,.pdf,.png,.jpg}
\else
  \DeclareGraphicsExtensions{.eps}
\fi

\allowdisplaybreaks[2]
\numberwithin{equation}{section}

\newcommand{\dt}{\Delta t}
\newcommand{\Pj}{\mathbb P}
\newcommand{\Id}{\mathrm{Id}}
\newcommand{\Ecal}{E}
\newcommand{\Escr}{\mathscr E}
\newcommand{\D}{\mathcal D_3}
\newcommand{\I}{I_3}

\newsiamremark{remark}{Remark}
\newsiamremark{hypothesis}{Hypothesis}
\crefname{hypothesis}{Hypothesis}{Hypotheses}
\newsiamthm{claim}{Claim}
\newsiamremark{fact}{Fact}
\crefname{fact}{Fact}{Facts}
\newsiamremark{assumption}{Assumption}

 \headers{Time-filtered backward differencing with rescaling}{X. Li and W. Wang}

\title{Stability and error analysis of a time-filtered GSAV scheme
	based on BDF2  for the Navier--Stokes equations\thanks{\funding{This work was supported by the Sichuan Science and
			Technology Program (grant 2026NSFSC0750).}}}

\author{Xiao Li\thanks{School of Mathematics, Southwestern University of Finance and
		Economics, Chengdu, 611130, China
  (\email{13053895246@163.com}).}
\and Weilong Wang\thanks{Corresponding author. School of Mathematics, Southwestern University
	of Finance and Economics, Chengdu, 611130, China
  (\email{wangwl@swufe.edu.cn}).}}

\usepackage{amsopn}

\ifpdf
\hypersetup{
	pdftitle={Stability and Error Analysis of a Time-Filtered GSAV Scheme
		Based on  BDF2 for the Navier-Stokes Equations},
	pdfauthor={Xiao Li and Weilong Wang}
}
\fi

\begin{document}
	
	\maketitle

	\begin{abstract}
		We analyze a time-filtered BDF2--GSAV scheme for the incompressible
		Navier--Stokes equations with no-slip boundary conditions in two and three
		dimensions. Each step consists of a linear Stokes solve, a GSAV
		correction, and a time filter; pressure is recovered separately.
		For zero forcing, we prove an unconditional augmented-energy dissipation
		law and velocity bounds in $\ell^\infty(H)\cap\ell^2(V)$ controlled by
		the starting histories.
		Under suitable strong-solution regularity and starting-accuracy conditions, 
		we establish third-order temporal error estimates for the predictor and numerical 
		velocities in \(\ell^\infty(H^1)\cap\ell^2(H^2)\) and the postprocessed pressure 
		in \(\ell^2(H^1)\) for sufficiently small time steps.
		Two-dimensional numerical experiments illustrate temporal convergence, unforced 
		energy dissipation, and transient regularized cavity flow.
	\end{abstract}
	
	

	\section{Introduction}\label{sec:intro}
	
	We consider the incompressible Navier--Stokes equations
	\begin{equation}\label{eq:NS}
		\begin{aligned}
			u_t+(u\cdot\nabla)u-\nu\Delta u+\nabla p&=f,
			&&\text{in }\Omega\times(0,T],\\
			\nabla\cdot u&=0,&&\text{in }\Omega\times(0,T],\\
			u(\cdot,0)&=u_0,&&\text{in }\Omega,\\
			u&=0,&&\text{on }\partial\Omega\times(0,T].
		\end{aligned}
	\end{equation}
	
	Here, $\Omega\subset\mathbb R^d$ ($d=2,3$) is a bounded, connected, and
	Lipschitz domain, $\nu>0$, and the pressure has zero mean.
	Efficient time discretization of \eqref{eq:NS} poses challenges due to the 
	nonlinear convection term and the incompressibility constraint. Fully implicit 
	treatment of convection generally requires a nonlinear solve at every step. 
	Projection and splitting methods can decouple velocity and pressure, although 
	splitting errors can limit temporal accuracy~\cite{Guermond2006,Prohl1996}.
	These considerations motivate the development of linear time-stepping schemes
	with discrete energy estimates.
	
	For sufficiently smooth solutions, the kinetic energy $K(u)=\tfrac12\|u\|^2$
	satisfies the energy identity
	\begin{equation}\label{eq:energy-identity}
		\frac{d}{dt}K(u(t))
		=-\nu\|\nabla u(t)\|^2+(f(t),u(t)).
	\end{equation}
	Scalar auxiliary variable (SAV) and generalized SAV (GSAV) methods provide
	a framework for obtaining discrete energy estimates while keeping each
	time step linear~\cite{HS2022,SAV2018,Shen2019}.
	In the context of Navier--Stokes equations, this approach has led to various
	schemes, including periodic IMEX--SAV methods~\cite{HS2021},
	SAV pressure-correction methods~\cite{Li2020}, and consistent-splitting
	GSAV methods with no-slip boundaries~\cite{HS2023,LS2023}.
	Ji and Liao~\cite{JiLiao2024} provided a unified $L^2$ error analysis
	for SAV--BDF schemes.
	To pursue higher-order accuracy, Wu, Huang, and Shen~\cite{WHS2022} combined
	high-order BDF formulas with SAV rescaling and a pressure Poisson equation,
	while Huang and Shen~\cite{HS2026} constructed fully decoupled second- to
	fourth-order consistent-splitting schemes and proved optimal-order error
	estimates for both velocity and pressure.
	
	Time filters provide a postprocessing mechanism to raise the temporal order
	without solving additional equations. On uniform time grids, a suitable
	postfilter can elevate backward Euler to second order~\cite{GL2018}
	and BDF2 to third order~\cite{DGGL2020}.
	Li et al.~\cite{LWFL2025} integrated time filters with first- and second-order
	pressure-correction schemes to obtain second- and third-order schemes,
	respectively. Specifically, they prove unconditional stability for both the 
	standard and rotational first-order pressure-correction schemes with time 
	filtering, and derive a velocity error estimate for the filtered standard scheme. 
	Auxiliary-variable time filters have also been explored for natural 
	convection~\cite{Jiang2025} and variable-step Navier--Stokes schemes~\cite{ZH2025}.
	Furthermore, for variable-density two-phase flows, Song et al.~\cite{Song2026}
	developed a third-order, fully decoupled time-filtered scheme.
	
	Motivated by the above works, we combine a BDF2 predictor with third-order
	convection extrapolation, a GSAV correction, and a time filter with weight
	\(2/11\)~\cite{DGGL2020}. The GSAV correction is applied before the time filter,
	and the filtered numerical velocities are used in both the BDF2 history term
	and the convection extrapolation. Each main time step requires one linear
	Stokes solve in the divergence-free space. The pressure is recovered from the
	filtered velocity and the current forcing by a separate Poisson solve,
	requiring no pressure history. For the proposed scheme, we prove the
	following theoretical results:
	\begin{enumerate}
		\item[(i)] For zero forcing, Theorem~\ref{thm:modified} establishes an 
		unconditional augmented-energy dissipation law for every \(\dt>0\), 
		together with uniform-in-time \(L^2\) and accumulated gradient bounds 
		for the filtered velocity \(u^j\).
		
		\item[(ii)] Under the stated Stokes and strong-solution regularity 
		assumptions, Theorem~\ref{thm:error} provides third-order temporal error 
		estimates for the filtered and predictor velocities in \(\ell^\infty(H^1)\cap\ell^2(H^2)\) 
		and for the postprocessed pressure in \(\ell^2(H^1)\), for sufficiently small 
		time steps.
	\end{enumerate}
	
	To establish these theoretical results, the rigorous proof overcomes three 
	technical challenges. First, rewriting the predictor equation in terms of the 
	filtered velocity yields a BDF3 difference, a viscous interpolation term, and a 
	GSAV perturbation. We use the multistep multiplier approach~\cite{HS2021,NO1981} 
	to derive paired discrete energy identities for the difference and interpolation 
	operators. Second, the quartic GSAV rescaling~\cite{HS2022} and the first-order 
	estimate \(|1-\xi^j|=O(\dt)\) yield \(\alpha^j=O(\dt^4)\), rendering the perturbation 
	coefficient \(\alpha^j/\dt\) third-order. Finally, the pressure error estimate 
	follows from the Poisson recovery and the strong error estimates for the filtered 
	velocity. The analysis avoids spatial inverse inequalities and time derivatives 
	of the pressure.
	
	The rest of the paper is organized as follows. Section~\ref{sec:prelim}
	provides the functional setting and discrete preliminaries. In
	Section~\ref{sec:scheme}, we present the time-discrete scheme and prove
	its unconditional stability for zero forcing. Section~\ref{sec:error}
	provides the third-order error estimates, noting that the three-dimensional
	result is conditional on the assumed regular strong solution.
	Section~\ref{sec:numerics} presents the numerical experiments, and
	Section~\ref{sec:conclusions} concludes the paper.
	
	\section{Preliminaries}\label{sec:prelim}
	\subsection{Functional setting}
	We first introduce some notation. For a Banach space \(W\), let \(L^p(0,T;W)\), \(H^k(0,T;W)\), and 
	\(C([0,T];W)\) denote the standard Bochner spaces, and write \(v(t)\) for 
	\(v(\cdot,t)\). The inner product and norm in \(L^2(\Omega)\) are denoted 
	by \((\cdot,\cdot)\) and \(\|\cdot\|\), respectively.
	
	The functional spaces are
	\[
	X=H_0^1(\Omega)^d,\qquad
	Q=L_0^2(\Omega),\qquad
	Q_1=H^1(\Omega)\cap Q,
	\]
	and \(H\) is the \(L^2\) closure of smooth compactly supported
	solenoidal fields.
	
	Set $V=X\cap H$ and equip it with the inner product
	\[
	(v,w)_V=(\nabla v,\nabla w).
	\]
	
	The induced norm is $\|v\|_V=\|\nabla v\|$.
	Poincar\'e's inequality gives \(\|v\|\le C_P\|\nabla v\|\) for \(v\in X\).
	The dual norm on \(V'\) is
	\[
	\|g\|_{-1}=\sup_{0\ne v\in V}\frac{|\langle g,v\rangle|}{\|v\|_V}.
	\]
	
	Let $\Pj:L^2(\Omega)^d\to H$ be the orthogonal Leray projection, so that
	every $v\in L^2(\Omega)^d$ admits the Helmholtz decomposition
	$v=\Pj v+\nabla\phi$ with a unique $\phi\in Q_1$.
	
	Consequently,
	\begin{equation}\label{eq:orthog}
		(v,\nabla q)=0\qquad(v\in H,\ q\in H^1(\Omega)).
	\end{equation}
	
	The positive self-adjoint Dirichlet Stokes operator $A$ has domain
	\[
	D(A)=\{v\in V:\exists g\in H,\ 
	(\nabla v,\nabla w)=(g,w)\ \forall w\in V\}.
	\]
	
	For $v\in D(A)$, set $Av=g$.
	Then $D(A^{1/2})=V$ with $\|A^{1/2}v\|=\|v\|_V$ for $v\in V$, and we equip $D(A)$
	with the norm $\|Av\|$.
	
	Throughout the paper, we assume that $\Omega$ has a $C^2$ boundary
	or is a convex polygon or polyhedron and that
	\[
	D(A)=H^2(\Omega)^d\cap V.
	\]
	
	For \(v\in D(A)\), we have \(Av=-\Pj\Delta v\).
	Stokes regularity~\cite{GR1986} gives
	\[
	\|v\|_{H^2}\le C_A\|Av\|\quad\text{for all }v\in D(A).
	\]
	
	Define the skew-symmetric trilinear form
	\[
	b(w,u,v)=\tfrac12((w\cdot\nabla)u,v)-\tfrac12((w\cdot\nabla)v,u),
	\qquad w,u,v\in X.
	\]
	
	For \(a,u\in V\), set \(\langle B(a,u),v\rangle=b(a,u,v)\) for all \(v\in V\).
	If \((a\cdot\nabla)u\in L^2(\Omega)^d\), then
	\(B(a,u)=\Pj((a\cdot\nabla)u)\). Since \(b\) is skew-symmetric, we have
	\[
	\langle B(a,v),v\rangle=0
	\qquad \forall a,v\in V.
	\]
	
	For $d=2,3$, the following bounds hold:
	\begin{align}
		\|B(a,u)\|_{-1}&\le C\|a\|_V\|u\|_V,
		&&a,u\in V,\notag\\
		\|B(a,v)\|+\|B(v,a)\|&\le C\|a\|_V\|Av\|,
		&&a\in V,\ v\in D(A).\label{eq:Bstrong}
	\end{align}
	
	By bilinearity and~\eqref{eq:Bstrong},
	\begin{equation}\label{eq:NLdiff}
		\|B(v+e,v+e)-B(v,v)\|
		\le C\|Av\|\|e\|_V+C\|e\|_V\|Ae\|,
		\qquad v,e\in D(A).
	\end{equation}
	
	Both~\eqref{eq:Bstrong} and~\eqref{eq:NLdiff} remain valid for the
	corresponding unprojected convection terms.
	
	Finally, for $a,\nu,\dt>0$, let $J=(a\Id+\nu\dt A)^{-1}:H\to D(A)$,
	where $\Id$ denotes the identity on $H$. Testing the resolvent equation
	with $AJv$ and $Jg$, respectively, gives
	\begin{align}
		\|Jv\|_V&\le a^{-1}\|v\|_V,&&v\in V,\label{eq:resV}\\
		\|A^{1/2}Jg\|&\le(2\sqrt{a\nu\dt})^{-1}\|g\|,
		&&g\in H.\label{eq:resH}
	\end{align}
	
	\subsection{Time operators and discrete estimates}
	Let $\dt>0$ and $t_j=j\dt$ for $0\le j\le N$, where $N\ge3$
	and $N\dt\le T$. For $3\le j\le N$, define
	\begin{align}
		v^{*,j}&=3v^{j-1}-3v^{j-2}+v^{j-3},\notag\\
		\I[v^j]&=(11v^j-6v^{j-1}+6v^{j-2}-2v^{j-3})/9,\label{eq:I}\\
		\D[v^j]&=(11v^j-18v^{j-1}+9v^{j-2}-2v^{j-3})/6.\label{eq:D}
	\end{align}
	
	With the same notation, these operators are also applied to the exact
	values \(v(t_j)\) and to the numerical velocity sequence below.

	Let $\{v^j\}$ be a sequence in a Hilbert space $Y$, and let $m$ be an
	integer with $3\le m\le N$. For $3\le j\le m$, the Cauchy--Schwarz
	inequality gives the pointwise bounds
	\begin{align}
		\|v^{*,j}\|_Y^2&\le19\sum_{\ell=j-3}^{j-1}\|v^\ell\|_Y^2,\label{eq:histstar-pt}\\
		\|v^{*,j}\|_Y^2&\le49\max_{j-3\le\ell\le j-1}\|v^\ell\|_Y^2,\label{eq:histstar}\\
		\|\I[v^j]\|_Y^2&\le\frac{197}{81}
		\sum_{\ell=j-3}^j\|v^\ell\|_Y^2,\label{eq:histI}
	\end{align}
	summing~\eqref{eq:histstar-pt} gives
	\begin{equation}\label{eq:histstarsum}
		\dt\sum_{j=3}^m\|v^{*,j}\|_Y^2
		\le57\dt\sum_{\ell=0}^{m-1}\|v^\ell\|_Y^2.
	\end{equation}

	Next, for a sequence \(v=\{v^j\}_{j\ge0}\) in a real Hilbert space \(Y\),
	following the Nevanlinna--Odeh multiplier approach~\cite{NO1981}, we
	introduce the multiplier
	\[
	\mathcal M(v^j)=v^j-\tfrac{1}{10}v^{j-1},\qquad j\ge1,
	\]
	and, for \(j\ge2\), the multiplier energies
	\[
	\begin{aligned}
		\mathcal Q_{\mathrm{D}}^j(v)
		&=\tfrac{1}{6}\|v^{j-2}-\tfrac{23}{10}v^{j-1}+\tfrac{11}{5}v^j\|_Y^2
		+\tfrac{1}{6}\|v^{j-1}-\tfrac{52}{25}v^j\|_Y^2
		+\tfrac{603}{5000}\|v^j\|_Y^2,\\
		\mathcal Q_{\mathrm{I}}^j(v)
		&=\tfrac{1}{9}\|v^{j-2}-v^{j-1}+\tfrac{9}{10}v^j\|_Y^2
		+\tfrac{7}{30}\|v^{j-1}-\tfrac{9}{14}v^j\|_Y^2
		+\tfrac{1643}{6300}\|v^j\|_Y^2.
	\end{aligned}
	\]

	\Needspace{12\baselineskip}
	\begin{lemma}[Multiplier energy identities]\label{lem:multiplier}
		For all \(j\ge3\),
		\begin{align}
			(\D[v^j],&\mathcal M(v^j))_Y
			=\mathcal Q_{\mathrm{D}}^j(v)-\mathcal Q_{\mathrm{D}}^{j-1}(v)\nonumber\\
			&+\tfrac{1}{6}\|v^j-\tfrac{23}{10}v^{j-1}
			+\tfrac{23}{10}v^{j-2}-v^{j-3}\|_Y^2
			+\tfrac{11}{600}\|v^j-v^{j-1}\|_Y^2,
			\label{eq:time-G-identity}\\[1ex]
			(\I[v^j],&\mathcal M(v^j))_Y
			=\mathcal Q_{\mathrm{I}}^j(v)-\mathcal Q_{\mathrm{I}}^{j-1}(v)
			+\tfrac{37}{72}\|v^j\|_Y^2\nonumber\\
			&+\tfrac{1}{9}\|v^j-v^{j-1}+v^{j-2}-v^{j-3}\|_Y^2\nonumber\\
			&+\tfrac{11}{90}\|v^j-\tfrac{1}{2}v^{j-1}+v^{j-2}\|_Y^2
			+\tfrac{1}{36}\|v^j+v^{j-1}\|_Y^2.
			\label{eq:viscous-G-identity}
		\end{align}
		
		Moreover, there exist constants \(c,C>0\), independent of \(j\), such that
		\begin{equation}\label{eq:Q-equiv}
			c\sum_{\ell=j-2}^{j}\|v^\ell\|_Y^2
			\le \mathcal Q_\star^j(v)
			\le C\sum_{\ell=j-2}^{j}\|v^\ell\|_Y^2,
			\qquad j\ge2,\quad \star\in\{\mathrm D,\mathrm I\}.
		\end{equation}
	\end{lemma}
	\begin{proof}
		Expanding both sides via~\eqref{eq:I}--\eqref{eq:D} and the definitions
		of \(\mathcal M\), \(\mathcal Q_{\mathrm D}^j\), and \(\mathcal Q_{\mathrm I}^j\),
		and comparing the coefficients of \((v^{j-p},v^{j-q})_Y\) for
		\(0\le p,q\le 3\), we obtain \eqref{eq:time-G-identity} and
		\eqref{eq:viscous-G-identity} by a direct algebraic verification.
		
		For \eqref{eq:Q-equiv}, each \(\mathcal Q_\star^j\) is a positive
		definite quadratic form on \((v^j,v^{j-1},v^{j-2})\) whose symmetric
		matrix has entries independent of \(j\). Hence its eigenvalues are
		bounded below by some \(c>0\) and above by some \(C<\infty\), uniformly
		in \(j\), which gives \eqref{eq:Q-equiv}.
	\end{proof}

	Finally, we record maximum and weighted \(\ell^2\) stability bounds for the
	linear recurrence \(\I[v^j]=s^j\), which allow us to transfer estimates
	from \(\{s^j\}\) to \(\{v^j\}\).
	
	\begin{lemma}[Stability of the linear recurrence for $\I$]\label{lem:inverse}
		Let \(\{v^j\}_{j=0}^m\) and \(\{s^j\}_{j=3}^m\) (\(m\ge3\)) be sequences in a
		Hilbert space \(Y\) satisfying \(\I[v^j]=s^j\) for \(3\le j\le m\). Then
		\begin{align}
			\max_{0\le j\le m}\|v^j\|_Y
			&\le C\left(\sum_{j=0}^2\|v^j\|_Y+
			\max_{3\le j\le m}\|s^j\|_Y\right),\label{eq:invmax}\\
			\dt\sum_{j=0}^m\|v^j\|_Y^2
			&\le C\left(\dt\sum_{j=0}^2\|v^j\|_Y^2+
			\dt\sum_{j=3}^m\|s^j\|_Y^2\right),\label{eq:invsum}
		\end{align}
		where \(C>0\) is independent of \(m\) and \(\dt\).
	\end{lemma}
	
	\begin{proof}
		By~\eqref{eq:I}, the relation \(\I[v^j]=s^j\) reads
		\begin{equation}\label{eq:inverse-recurrence}
			v^j=\frac{6}{11}v^{j-1}-\frac{6}{11}v^{j-2}
			+\frac{2}{11}v^{j-3}+\frac{9}{11}s^j.
		\end{equation}
		
		Replacing \(j\) by \(j-1\) in~\eqref{eq:inverse-recurrence} and substituting 
		the resulting expression for \(v^{j-1}\) into the recurrence at level \(j\) give
		\begin{equation}\label{eq:vj-compressed}
			v^j=\frac{-30v^{j-2}-14v^{j-3}+12v^{j-4}}{121}
			+\frac{9}{11}s^j+\frac{54}{121}s^{j-1},\qquad 4\le j\le m.
		\end{equation}
		
		Assume first that \(m\ge4\). Taking the maximum over \(4\le j\le m\) in 
		\eqref{eq:vj-compressed}, applying the triangle inequality, and absorbing 
		the history terms give
		\begin{equation}\label{eq:vmax-pre}
			\frac{65}{121}\max_{0\le j\le m}\|v^j\|_Y
			\le \max_{0\le j\le3}\|v^j\|_Y
			+\frac{153}{121}\max_{3\le j\le m}\|s^j\|_Y.
		\end{equation}
		
		Similarly, taking the weighted \(\ell^2\) norm over \(4\le j\le m\) in 
		\eqref{eq:vj-compressed} and applying Minkowski's inequality yield
		\begin{equation}\label{eq:vsum-pre}
			\frac{65}{121}\left(\dt\sum_{j=0}^{m}\|v^j\|_Y^2\right)^{1/2}
			\le \left(\dt\sum_{j=0}^{3}\|v^j\|_Y^2\right)^{1/2}
			+\frac{153}{121}\left(\dt\sum_{j=3}^{m}\|s^j\|_Y^2\right)^{1/2}.
		\end{equation}
		
		Setting \(j=3\) in~\eqref{eq:inverse-recurrence} and applying
		the triangle inequality give
		\begin{equation}\label{eq:v3-bound}
			\|v^3\|_Y\le C\left(\sum_{j=0}^2\|v^j\|_Y+\|s^3\|_Y\right).
		\end{equation}
		
		Substituting \eqref{eq:v3-bound} and its square into \eqref{eq:vmax-pre} 
		and \eqref{eq:vsum-pre}, respectively, eliminates the \(j=3\) terms, yielding 
		\eqref{eq:invmax}--\eqref{eq:invsum} for \(m\ge4\). The case \(m=3\) follows 
		directly from~\eqref{eq:v3-bound}.
	\end{proof}

	\section{The Time-Filtered BDF2--GSAV Scheme and Its Stability}\label{sec:scheme}
	\subsection{The time-discrete scheme}
	Let $\Ecal(v)=K(v)+C_0=\tfrac12\|v\|^2+C_0$, where $C_0>0$. For
	$n=2,\ldots,N-1$, given $(u^n,u^{n-1},u^{n-2})$ and $R^n$, we find
	$(u^{n+1},p^{n+1},R^{n+1})$ via the following steps.
	
	\Needspace{5\baselineskip}
	\smallskip
	\noindent\emph{Step 1.}
	Find $\widetilde u^{n+1}\in V$ such that
	\begin{equation}\label{eq:predictor}
		\begin{aligned}
			&\left(\frac{3\widetilde u^{n+1}-4u^n+u^{n-1}}{2\dt},v\right)
			+\nu(\nabla\widetilde u^{n+1},\nabla v)\\
			&\hphantom{\left(\frac{3\widetilde u^{n+1}-4u^n+u^{n-1}}{2\dt}\right.}
			+\langle B(u^{*,n+1},u^{*,n+1}),v\rangle
			=(f(t_{n+1}),v),\qquad v\in V.
		\end{aligned}
	\end{equation}
	
	\smallskip
	\noindent\emph{Step 2.}
	Update the auxiliary variable $R^{n+1}$ by
	\begin{equation}\label{eq:Rlaw}
		\frac{R^{n+1}-R^n}{\dt}
		=-\frac{R^{n+1}}{\Ecal(\widetilde u^{n+1})}
		\nu\|\widetilde u^{n+1}\|_V^2
		+(f(t_{n+1}),\widetilde u^{n+1}).
	\end{equation}
	
	\smallskip
	\noindent\emph{Step 3.}
	Compute \(\widehat u^{n+1}\) by
	\begin{equation}\label{eq:eta}
		\widehat u^{n+1}=\eta^{n+1}\widetilde u^{n+1},
	\end{equation}
	where
	\[
	\xi^{n+1} = \frac{R^{n+1}}{\Ecal(\widetilde u^{n+1})},
	\qquad
	\eta^{n+1}= 1-(1-\xi^{n+1})^4.
	\]
	
	\smallskip
	\noindent\emph{Step 4.}
	Apply the time filter to obtain $u^{n+1}$:
	\begin{equation}\label{eq:filter}
		u^{n+1}=\widehat u^{n+1}
		-\frac2{11}\left(\widehat u^{n+1}
		-3u^n+3u^{n-1}-u^{n-2}\right).
	\end{equation}
	
	\smallskip
	\noindent\emph{Step 5.}
	Find $p^{n+1}\in Q_1$ such that
	\begin{equation}\label{eq:pressure}
		(\nabla p^{n+1},\nabla q)
		=\left(
		f(t_{n+1})
		-(u^{n+1}\cdot\nabla)u^{n+1}
		+\nu\Delta u^{n+1},\nabla q
		\right),
		\quad q\in Q_1.
	\end{equation}

	\subsection{Stability analysis}
	
	To establish the stability, we set \(Q_R=R^2/C_0\) and \(L=16(1+Q_R)^7\). 
	Define the auxiliary functional \(S^j\) and the augmented energy \(\Escr^j\) by
	\[
	\begin{aligned}
		S^j &= \|2u^j-u^{j-1}\|_V^2
		+2\|u^{j-1}\|_V^2
		+\|u^{j-1}-u^{j-2}\|_V^2,\\
		\Escr^j &= R^j+\frac{\nu\dt}{18L}S^j.
	\end{aligned}
	\]
	
	\begin{theorem}[Unconditional stability]\label{thm:modified}
		Assume \(f=0\), \(u^0,u^1,u^2\in V\), and that the starting scalar
		\(R^2\) is nonnegative. For every \(\dt>0\) and every \(3\le j\le N\),
		we have \(0\le R^j\le R^{j-1}\le R^2\) and
		\begin{equation}\label{eq:accepted-energy-law}
			\Escr^j-\Escr^{j-1}+\gamma\nu\dt\|u^j\|_V^2\le0,
		\end{equation}
		where $\gamma=1/(12L)$.
		In addition, the velocity satisfies
		\[
		\max_{0\le j\le N}\|u^j\|^2
		+\nu\dt\sum_{j=0}^{N}\|u^j\|_V^2
		\le C\left(
		1+\sum_{j=0}^2\|u^j\|^2
		+\nu\dt\sum_{j=0}^2\|u^j\|_V^2
		\right),
		\]
		where \(C>0\) depends only on \(R^2\) and \(C_0\).
	\end{theorem}
	\begin{proof}
		When \(f=0\), equation~\eqref{eq:Rlaw} reduces to
		\begin{equation}\label{eq:scalar-decay}
			R^j-R^{j-1}=-\dt\nu\xi^j\|\widetilde u^j\|_V^2.
		\end{equation}
		
		Substituting \(\xi^j=R^j/\Ecal(\widetilde u^j)\) and solving for
		\(R^j\), we obtain
		\[
		R^j=\frac{R^{j-1}\Ecal(\widetilde u^j)}
		{\Ecal(\widetilde u^j)+\dt\nu\|\widetilde u^j\|_V^2}.
		\]
		
		Since \(\Ecal(\widetilde u^j)\ge C_0>0\) and \(R^2\) is nonnegative,
		induction on \(j\) gives
		\begin{align}
			0\le R^j &\le R^{j-1}\le R^2,
			\notag\\
			0\le \xi^j &= \frac{R^j}{\Ecal(\widetilde u^j)}
			\le \frac{R^{j-1}}{C_0}\le Q_R.
			\label{eq:R-xi-bounds}
		\end{align}
		
		Next, estimate the corrected velocity. By~\eqref{eq:R-xi-bounds}, we have
		$|1-\xi^j|\le1+\xi^j\le1+Q_R$, and factoring $1-(1-\xi^j)^4$ gives
		\begin{equation}\label{eq:eta-bound}
			|\eta^j|
			=\xi^j\left|\sum_{k=0}^3(1-\xi^j)^k\right|
			\le\xi^j\sum_{k=0}^3|1-\xi^j|^k
			\le4(1+Q_R)^3\xi^j.
		\end{equation}
		
		Squaring~\eqref{eq:eta-bound} and noting $\xi^j\le Q_R<1+Q_R$ yield
		\begin{equation}\label{eq:eta-square}
			(\eta^j)^2\le16(1+Q_R)^7\xi^j=L\xi^j.
		\end{equation}
		
		Combining~\eqref{eq:eta-square} with~\eqref{eq:eta}
		and~\eqref{eq:R-xi-bounds}, we obtain
		\begin{align}
			\|\widehat u^j\|^2
			&\le L\xi^j\|\widetilde u^j\|^2
			\le2L\xi^j\Ecal(\widetilde u^j)
			=2LR^j\le2LR^2,\label{eq:hatL2}\\
			\|\widehat u^j\|_V^2
			&\le L\xi^j\|\widetilde u^j\|_V^2.\label{eq:hatV}
		\end{align}
		
		Summing~\eqref{eq:hatV} and applying~\eqref{eq:scalar-decay} gives
		\[
		\nu\dt\sum_{j=3}^N\|\widehat u^j\|_V^2
		\le L\nu\dt\sum_{j=3}^N\xi^j\|\widetilde u^j\|_V^2
		=L(R^2-R^N)\le LR^2.
		\]
		
		Applying~\eqref{eq:invmax} and~\eqref{eq:invsum} to $\I[u^j]=\widehat u^j$
		and using~\eqref{eq:hatL2} and the preceding bound, we obtain
		\begin{align}
			\max_{0\le j\le N}\|u^j\|^2
			&\le C_1\left(\sum_{j=0}^2\|u^j\|^2+1\right),\label{eq:weakL2}\\
			\nu\dt\sum_{j=0}^N\|u^j\|_V^2
			&\le C_1\left(\nu\dt\sum_{j=0}^2\|u^j\|_V^2+1\right),\label{eq:weakH1}
		\end{align}
		where $C_1$ depends only on $R^2$ and $C_0$. Adding~\eqref{eq:weakL2}
		and~\eqref{eq:weakH1} gives the stated velocity bound.
		
		Finally, we establish~\eqref{eq:accepted-energy-law}.
		Set $x=u^j$, $y=u^{j-1}$, $z=u^{j-2}$, $w=u^{j-3}$, and
		$s=\widehat u^j$. The filter formula~\eqref{eq:filter} gives
		\[
		6y=11x+6z-2w-9s.
		\]
		
		Substituting this relation into $S^j-S^{j-1}$ and expanding yields
		\[
		S^j-S^{j-1}+\frac32\|x\|_V^2+\mathcal W^j=9\|s\|_V^2,
		\]
		where
		\[
		\begin{aligned}
			\mathcal W^j
			&=\frac14\|2x-z-6s\|_V^2
			+\frac19\|-2x-2z+3w\|_V^2\\
			&\quad\quad\quad\quad\quad\ \ \quad+\frac1{126}\|7x+4z\|_V^2
			+\frac5{28}\|z\|_V^2.
		\end{aligned}
		\]
		
		Since $\mathcal W^j\ge0$, we obtain
		\begin{equation}\label{eq:S-bound}
			S^j-S^{j-1}+\frac32\|u^j\|_V^2\le9\|\widehat u^j\|_V^2.
		\end{equation}
		
		Multiplying~\eqref{eq:S-bound} by $\frac{\nu\dt}{18L}$, adding~\eqref{eq:scalar-decay},
		and using~\eqref{eq:hatV} and~\eqref{eq:R-xi-bounds}, we obtain
		\begin{align*}
			\Escr^j-\Escr^{j-1}+\gamma\nu\dt\|u^j\|_V^2
			=(R^j-R^{j-1})+\frac{\nu\dt}{18L}(S^j-S^{j-1})
			+\frac{\nu\dt}{12L}\|u^j\|_V^2\\
			\le-\dt\nu\xi^j\|\widetilde u^j\|_V^2
			+\frac{\nu\dt}{2L}\|\widehat u^j\|_V^2\le-\frac{1}{2}\dt\nu\xi^j\|\widetilde u^j\|_V^2\le0.
		\end{align*}
		
		Since $S^j\ge0$ and $R^j\ge0$, we have $\Escr^j\ge R^j\ge0$
		for all $j\ge2$. This completes the proof.
	\end{proof}

	\section{Error Analysis}\label{sec:error}
	\subsection{Assumptions and consistency}\label{subsec:error-assumptions}
	
	\begin{assumption}[Regularity]\label{ass:regularity}
		Assume \(d=2,3\) and that \eqref{eq:NS} admits a strong solution
		\((u,p)\) on \([0,T]\) satisfying
		\begin{equation*}
			u\in H^4(0,T;H)\cap H^3(0,T;D(A)),\ 
			p\in C([0,T];Q_1),\ 
			f\in C([0,T];L^2(\Omega)^d),
		\end{equation*}
		so that, by the Bochner--Sobolev and Hilbert-space trace embeddings,
	\[
	u\in C([0,T];D(A))\cap C^3([0,T];V).
	\]
	\end{assumption}
	
	Denote the errors by
	\[
	e^j=u^j-u(t_j), \qquad \widetilde e^j=\widetilde u^j-u(t_j),
	\qquad e_p^j=p^j-p(t_j).
	\]
	
	For the auxiliary variable, let \(R(t)=\Ecal(u(t))\) be its exact
	value and set
	\[
	r^j=R^j-R(t_j).
	\]

	To measure the truncation error of the scheme, define the consistency
	residual at \(t_j\) by
	\begin{equation}\label{eq:rho}
		\rho^j=\frac{\D[u(t_j)]}{\dt}+\nu A\I[u(t_j)]
		+B(u^*(t_j),u^*(t_j))-\Pj f(t_j),\quad 3\le j\le N.
	\end{equation}
	
	\begin{lemma}[Consistency estimates]\label{lem:consistency}
		Under Assumption~\ref{ass:regularity}, the following estimates hold:
		\begin{gather}
			\|\I[u(t_j)]-u(t_j)\|_V+\|u^*(t_j)-u(t_j)\|_V 
			\le C\dt^3,\quad 3\le j\le N,\label{eq:cons-point-V}\\
			\dt\sum_{j=3}^N\Bigl(
			\|\rho^j\|^2
			+\|A(\I[u(t_j)]-u(t_j))\|^2
			\Bigr)\le C\dt^6.\label{eq:cons-sum}
		\end{gather}
	\end{lemma}
	
	\begin{proof}
		Taylor's formula and Assumption~\ref{ass:regularity} yield~\eqref{eq:cons-point-V}.
		Moreover, the integral form of Taylor's theorem on \(J_j=(t_{j-3},t_j)\) gives
		\begin{gather}
			\left\|\frac{\D[u(t_j)]}{\dt}-u_t(t_j)\right\| \le C\dt^{5/2}\|u_{tttt}\|_{L^2(J_j;H)},\label{eq:taylor-D}\\
			\|A(\I[u(t_j)]-u(t_j))\| \le C\dt^{5/2}\|Au_{ttt}\|_{L^2(J_j;H)}.\label{eq:taylor-A}
		\end{gather}
		
		By~\eqref{eq:Bstrong}, \eqref{eq:cons-point-V}, and \(u\in C([0,T];D(A))\),
		we have
		\begin{align*}
			&\|B(u^*(t_j),u^*(t_j))-B(u(t_j),u(t_j))\|\\
			&\quad\le C\bigl(\|Au^*(t_j)\|+\|Au(t_j)\|\bigr)\|u^*(t_j)-u(t_j)\|_V
			\le C\dt^3.
		\end{align*}
		
		The exact solution satisfies
		\begin{equation}\label{eq:NS-H-tj}
			u_t(t_j)+\nu Au(t_j)+B(u(t_j),u(t_j))=\Pj f(t_j).
		\end{equation}
		
		Using~\eqref{eq:NS-H-tj} to replace \(\Pj f(t_j)\) in~\eqref{eq:rho}, and 
		incorporating the bounds~\eqref{eq:taylor-D}, \eqref{eq:taylor-A}, and the 
		convection estimate, we obtain
		\begin{equation*}
			\|\rho^j\|
			\le C\dt^3+C\dt^{5/2}\bigl(\|Au_{ttt}\|_{L^2(J_j;H)}+\|u_{tttt}\|_{L^2(J_j;H)}\bigr).
		\end{equation*}
		
		Squaring the bounds for \(\|\rho^j\|\) and~\eqref{eq:taylor-A}, multiplying 
		by \(\dt\), and summing over \(j=3,\ldots,N\), we obtain
		\begin{align*}
			&\dt\sum_{j=3}^N\Bigl(
			\|\rho^j\|^2
			+\|A(\I[u(t_j)]-u(t_j))\|^2
			\Bigr)\\
			&\quad\le C\dt^6\Bigl(
			1+\|Au_{ttt}\|_{L^2(0,T;H)}^2
			+\|u_{tttt}\|_{L^2(0,T;H)}^2
			\Bigr)
			\le C\dt^6.
		\end{align*}
		
		This completes the proof.
	\end{proof}
	
	\Needspace{18\baselineskip}
	\subsection{Third-order velocity and pressure estimates}\label{subsec:error-estimates}

	\begin{theorem}[Error estimates of the scheme]\label{thm:error}
		Under Assumption~\ref{ass:regularity}, set \(R^2=\Ecal(u^2)\)
		and suppose that the starting velocities satisfy
		\begin{equation}\label{eq:start-velocity}
			\sum_{j=0}^2\|e^j\|_V^2
			+\nu\dt\sum_{j=0}^2\|Ae^j\|^2
			\le C_s\dt^6
		\end{equation}
		for some constant \(C_s>0\) independent of \(\dt\) and \(N\). Then, for sufficiently small \(\dt\), the 
		scheme~\eqref{eq:predictor}--\eqref{eq:filter} with pressure recovery~\eqref{eq:pressure} 
		is uniquely solvable for \(3\le j\le N\), and its solution satisfies
		\begin{subequations}\label{eq:final-error}
			\begin{align}
				\max_{0\le j\le N}\|e^j\|_V
				+\left(\nu\dt\sum_{j=0}^{N}\|Ae^j\|^2\right)^{1/2}
				&\le C\dt^3,\label{eq:final-velocity}\\
				\max_{3\le j\le N}\|\widetilde e^j\|_V
				+\left(\nu\dt\sum_{j=3}^{N}\|A\widetilde e^j\|^2\right)^{1/2}
				&\le C\dt^3,\label{eq:final-predictor}\\
				\left(\dt\sum_{j=3}^{N}\|e_p^j\|_{H^1}^2\right)^{1/2}
				&\le C\dt^3,\label{eq:final-pressure}
			\end{align}
		\end{subequations}
		where \(C>0\) is independent of \(\dt\) and \(N\).
	\end{theorem}
	
	\begin{proof}
		Set
		\begin{equation}\label{eq:X}
			\begin{aligned}
				\mathcal X_m
				={}\max_{0\le\ell\le m}\|e^\ell\|_V^2
				+\nu\dt\sum_{\ell=3}^{m}\|A\I[e^\ell]\|^2
				+\nu\dt\sum_{\ell=0}^{m}\|Ae^\ell\|^2,
				\quad 0\le m\le N.
			\end{aligned}
		\end{equation}
		By~\eqref{eq:start-velocity}, \(\mathcal X_2\le C_s\dt^6\).
		
		For \(3\le m\le N\), suppose that the scheme is uniquely solvable through 
		\(t_{m-1}\) and that \(\mathcal X_{m-1}\le\kappa\dt^6\) for some 
		\(\kappa\ge2C_s\). We shall prove that level \(m\) is uniquely solvable and 
		\(\mathcal X_m\le\kappa\dt^6\). Throughout this proof, \(C\) denotes a generic 
		constant independent of \(\kappa\) and \(m\).
		
		The induction hypothesis gives
		\begin{subequations}\label{eq:point-old}
			\begin{align}
				\|e^\ell\|_V
				&\le\sqrt{\kappa}\dt^3, \qquad 0\le\ell\le m-1,\label{eq:point-old-V}\\
				\|Ae^\ell\|
				&\le\nu^{-1/2}\sqrt{\kappa}\dt^{5/2}, \qquad 0\le\ell\le m-1.\label{eq:point-old-A}
			\end{align}
		\end{subequations}

		\noindent\textit{Step 1. Preliminary estimate for \(\|\widetilde e^j\|_V\).}
		For \(3\le j\le m\), since the velocity histories lie in \(D(A)\), \eqref{eq:predictor} uniquely determines \(\widetilde u^j\in D(A)\) and takes the projected form
		\begin{equation}\label{eq:pred-H}
			\frac{3\widetilde u^j-4u^{j-1}+u^{j-2}}{2\dt}
			+\nu A\widetilde u^j
			+B(u^{*,j},u^{*,j})
			=\Pj f(t_j).
		\end{equation}
		
		Let \(z^j \!=\!\widetilde u^j \!-\!\I[u(t_j)]\), \(e^{*,j}\!=\! u^{*,j}\!-\! u^*(t_j)\), and \(\mathcal C^j \!=\! B(u^{*,j},u^{*,j})\!-\! B(u^*(t_j),u^*(t_j))\).

		It follows from~\eqref{eq:I} and~\eqref{eq:D} that
		\begin{equation}\label{eq:DI-relation}
			\D[v^j]=\frac32\I[v^j] -2v^{j-1}+\frac12v^{j-2}.
		\end{equation}
		
		Subtracting~\eqref{eq:rho} from~\eqref{eq:pred-H} and using~\eqref{eq:DI-relation}, we obtain
		\begin{equation}\label{eq:pred-error}
			\left(\frac{3}{2\dt}\Id+\nu A\right)z^j
			=\frac{2e^{j-1}-\tfrac12e^{j-2}}{\dt}
			-\mathcal C^j-\rho^j.
		\end{equation}
		
		By~\eqref{eq:NLdiff}, \eqref{eq:histstar}, \eqref{eq:point-old}, and
		\(u\in C([0,T];D(A))\), we have
		\begin{equation}\label{eq:Lpoint}
			\|\mathcal C^j\|
			\le C\|Au^*(t_j)\|\|e^{*,j}\|_V
			+C\|e^{*,j}\|_V\|Ae^{*,j}\|
			\le C\sqrt{\kappa}\dt^3
			+C\kappa\dt^{11/2}.
		\end{equation}
		
		Applying~\eqref{eq:resV} and~\eqref{eq:resH} to~\eqref{eq:pred-error} with \(a=3/2\), and using Lemma~\ref{lem:consistency}, \eqref{eq:point-old}, and~\eqref{eq:Lpoint}, we obtain for \(\dt\le1\):
		\begin{equation}\label{eq:pred-V}
			\begin{aligned}
				\|\widetilde e^j\|_V
				&\le\|z^j\|_V
				+\|\I[u(t_j)]-u(t_j)\|_V\\
				&\le C\bigl(
				\|e^{j-1}\|_V+\|e^{j-2}\|_V
				+\sqrt{\dt}\|\mathcal C^j\|
				+\sqrt{\dt}\|\rho^j\|+\dt^3
				\bigr)\\
				&\le C\sqrt{\kappa}\dt^3
				+C\sqrt{\kappa}\dt^{7/2}
				+C\kappa\dt^6+C\dt^3\\
				&\le C(1+\sqrt{\kappa})\dt^3
				+C\kappa\dt^6.
			\end{aligned}
		\end{equation}

		\noindent\textit{Step 2. Estimates for \(r^j\) and \(\alpha^j\).}
		For \(\dt\le1\) satisfying \(\sqrt{\kappa}\dt^2+\kappa\dt^5\le1\), 
		estimate~\eqref{eq:pred-V} yields
		\[
		\|\widetilde e^j\|_V
		\le C\dt\left(
		\dt^2+\sqrt{\kappa}\dt^2+\kappa\dt^5
		\right)
		\le C\dt,\qquad 3\le j\le m.
		\]
		Hence, \(u(t_j)\) and \(\widetilde u^j\) remain in a fixed \(V\)-ball independent of \(\kappa\).
		
		Define \(\lambda(v)=\nu\|v\|_V^2/\Ecal(v)\). Since \(\lambda\ge0\), equation~\eqref{eq:Rlaw} uniquely determines \(R^m\).
		
		Let \(\delta_R^j=R(t_j)-R(t_{j-1})-\dt R'(t_j)\). By Taylor's formula with the integral remainder and Assumption~\ref{ass:regularity},
		\[
		\left|\delta_R^j\right|
		=\left|
		\int_{t_{j-1}}^{t_j}(s-t_{j-1})R''(s)\,ds
		\right|
		\le\frac{\dt^2}{2}
		\max_{0\le t\le T}|R''(t)|
		\le C\dt^2.
		\]
		
		The energy identity and \(R(t)=\Ecal(u(t))\) give
		\begin{equation}\label{eq:exact-R-update}
			\begin{aligned}
				R(t_j)-R(t_{j-1})
				&=\dt R'(t_j)+\delta_R^j\\
				&=\dt\left[
				-\lambda(u(t_j))R(t_j)
				+(f(t_j),u(t_j))
				\right]+\delta_R^j.
			\end{aligned}
		\end{equation}
		
		Multiplying~\eqref{eq:Rlaw} by \(\dt\) and subtracting~\eqref{eq:exact-R-update}, 
		we obtain
		\begin{equation}\label{eq:r-rec}
			\begin{aligned}
				(1\!+\!\dt\lambda(\widetilde u^j))r^j
				\!=\!{}r^{j-1}\!+\!\dt(f(t_j),\widetilde e^j)
				\!-\!\dt\left(
				\lambda(\widetilde u^j)\!-\!\lambda(u(t_j))
				\right)R(t_j)\!-\!\delta_R^j.
			\end{aligned}
		\end{equation}
		
		Using \(R^2=\Ecal(u^2)\), Poincar\'e's inequality, and~\eqref{eq:start-velocity}, 
		we have
		\[
		|r^2|
		=|\Ecal(u^2)-\Ecal(u(t_2))|
		=\frac12|(u^2+u(t_2),e^2)|
		\le C\|e^2\|_V
		\le C\dt^3.
		\]
		
		Since \(\Ecal(v)\ge C_0>0\), the function \(\lambda\) is Lipschitz continuous 
		on bounded subsets of \(V\). Using the uniform \(V\)-bounds and \(\lambda\ge0\) 
		in~\eqref{eq:r-rec}, we obtain
		\[
		\begin{aligned}
			|r^j|
			&\le |r^{j-1}|
			+\dt\|f(t_j)\|\|\widetilde e^j\|
			+\dt|\lambda(\widetilde u^j)
			-\lambda(u(t_j))|\,|R(t_j)|
			+|\delta_R^j|\\
			&\le |r^{j-1}|
			+C\dt\|\widetilde e^j\|_V+C\dt^2\\
			&\le |r^2|
			+C\dt\sum_{i=3}^j\|\widetilde e^i\|_V
			+C(j-2)\dt^2\\
			&\le C\dt^3+C(j-2)\dt^2
			\le C_R\dt,\qquad 3\le j\le m.
		\end{aligned}
		\]
		
		By the definitions of \(\xi^j\) and \(r^j\), the uniform \(V\)-bounds, 
		and Poincar\'e's inequality, we get
		\[
		\begin{aligned}
			|1-\xi^j|
			&=\frac{|\Ecal(\widetilde u^j)-R^j|}{\Ecal(\widetilde u^j)}
			=\frac{|\Ecal(\widetilde u^j)-\Ecal(u(t_j))-r^j|}{\Ecal(\widetilde u^j)}\\
			&\le\frac1{C_0}
			\left(
			\frac12|(\widetilde u^j+u(t_j),\widetilde e^j)|+|r^j|
			\right)\\
			&\le\frac1{C_0}
			\left[
			\frac{C_P^2}{2}
			\left(\|\widetilde u^j\|_V+\|u(t_j)\|_V\right)
			\|\widetilde e^j\|_V+|r^j|
			\right]\\
			&\le C\left(\|\widetilde e^j\|_V+|r^j|\right)
			\le C_\xi\dt.
		\end{aligned}
		\]
		
		Requiring \(C_\xi\dt\le1/2\) yields \(\eta^j=1-(1-\xi^j)^4
		\ge1-C_\xi^4\dt^4\ge\frac{15}{16}>\frac12\). Consequently,
		\begin{equation}\label{eq:alpha-bound}
			0\le\alpha^j
			:=(\eta^j)^{-1}-1
			=\frac{(1-\xi^j)^4}{\eta^j}
			\le2|1-\xi^j|^4
			\le2C_\xi^4\dt^4
			=:C_\alpha\dt^4.
		\end{equation}

		By~\eqref{eq:eta}--\eqref{eq:filter} and the induction hypothesis, 
		\(u^m\in D(A)\) is uniquely determined. Using Stokes regularity and the 
		unprojected version of~\eqref{eq:Bstrong}, we have
		\[
		\begin{aligned}
			&\bigl|
			(f(t_m)-(u^m\cdot\nabla)u^m
			+\nu\Delta u^m,\nabla q)
			\bigr|\\
			&\quad\le
			\left(
			\|f(t_m)\|+\|(u^m\cdot\nabla)u^m\|
			+\nu\|\Delta u^m\|
			\right)\|\nabla q\|\\
			&\quad\le C\left(
			1+\|u^m\|_V\|Au^m\|+\|Au^m\|
			\right)\|\nabla q\|,
			\qquad q\in Q_1.
		\end{aligned}
		\]
		
		Thus, Poincar\'e's inequality and the Lax--Milgram theorem yield a unique 
		\(p^m\in Q_1\) in~\eqref{eq:pressure}.
		
		\noindent\textit{Step 3. Error estimates for the velocity.}
		It follows from~\eqref{eq:eta}--\eqref{eq:filter} and~\eqref{eq:alpha-bound} that
		\begin{equation}\label{eq:predictor-filter-relation}
			\widetilde u^j=(1+\alpha^j)\I[u^j].
		\end{equation}
		
		Substituting~\eqref{eq:predictor-filter-relation} into~\eqref{eq:pred-H} and using \eqref{eq:DI-relation}, we obtain
		\begin{equation}\label{eq:equivalent}
			\begin{aligned}
				\frac{\D[u^j]}{\dt}
				+\nu A\I[u^j]+B(u^{*,j},u^{*,j})
				+\alpha^j\left(
				\frac{3}{2\dt}\I[u^j]+\nu A\I[u^j]
				\right)
				=\Pj f(t_j).
			\end{aligned}
		\end{equation}
		
		Subtracting~\eqref{eq:rho} from~\eqref{eq:equivalent} yields
		\begin{equation}\label{eq:error-eq}
			\begin{aligned}
				\frac{\D[e^j]}{\dt}+\nu A\I[e^j]
				={}&-\rho^j-\mathcal C^j\\
				&-\alpha^j\left(
				\frac{3}{2\dt}\Id+\nu A
				\right)
				\left(\I[e^j]+\I[u(t_j)]\right).
			\end{aligned}
		\end{equation}
		
		Let $\mathcal G^j$ denote the right-hand side of~\eqref{eq:error-eq}, and define
		\[
		\mathcal F^j
		=\mathcal Q_{\mathrm D}^j(e)
		+\nu\dt\mathcal Q_{\mathrm I}^j(Ae),
		\]
		where the quadratic forms are understood in $V$ and $H$, respectively.
		
		Taking the \(H\)-inner product of~\eqref{eq:error-eq}
		with \(\dt A\mathcal M(e^j)\), and applying
		\eqref{eq:time-G-identity} in \(V\) and
		\eqref{eq:viscous-G-identity} in \(H\), together with
		Young's inequality, we obtain
		
		\begin{equation}\label{eq:F-ineq}
			\begin{aligned}
				\mathcal F^j-\mathcal F^{j-1}
				+\frac{37}{72}&\nu\dt\|Ae^j\|^2\\
				&\le
				\dt(\mathcal G^j,A\mathcal M(e^j))\\
				&\le
				\frac{\nu\dt}{8}
				\left\|Ae^j-\frac1{10}Ae^{j-1}\right\|^2
				+\frac{2\dt}{\nu}\|\mathcal G^j\|^2\\
				&\le
				\frac{11\nu\dt}{800}
				\left(10\|Ae^j\|^2+\|Ae^{j-1}\|^2\right)
				+\frac{2\dt}{\nu}\|\mathcal G^j\|^2.
			\end{aligned}
		\end{equation}
		
		Summing~\eqref{eq:F-ineq} over \(j=3,\ldots,k\) and re-indexing, we get
		\[
		\begin{aligned}
			&\mathcal F^k
			+\frac{37}{72}\nu\dt\sum_{j=3}^k\|Ae^j\|^2\\
			&\quad\le\mathcal F^2
			+\frac{110\nu\dt}{800}\sum_{j=3}^k\|Ae^j\|^2
			+\frac{11\nu\dt}{800}\sum_{j=2}^{k-1}\|Ae^j\|^2
			+\frac{2\dt}{\nu}\sum_{j=3}^k\|\mathcal G^j\|^2\\
			&\quad\le\mathcal F^2
			+\frac{121\nu\dt}{800}\sum_{j=3}^k\|Ae^j\|^2
			+\frac{11\nu\dt}{800}\|Ae^2\|^2
			+\frac{2\dt}{\nu}\sum_{j=3}^k\|\mathcal G^j\|^2.
		\end{aligned}
		\]
		
		Absorbing the summation term into the left-hand side, we deduce
		\begin{equation}\label{eq:F-summed}
			\begin{aligned}
				\mathcal F^k
				+\frac{\nu\dt}{3}\sum_{j=3}^k\|Ae^j\|^2
				\le\mathcal F^2
				+\frac{11\nu\dt}{800}\|Ae^2\|^2
				+\frac{2\dt}{\nu}
				\sum_{j=3}^k\|\mathcal G^j\|^2,
				3\le k\le m.
			\end{aligned}
		\end{equation}
		
		Summing~\eqref{eq:histI} over \(j=3,\ldots,m\) and noting that each level occurs at most four times in the inner sums, we obtain
		\[
		\begin{aligned}
			\nu\dt\sum_{j=3}^m\|A\I[e^j]\|^2
			\le\frac{197}{81}\nu\dt
			\sum_{j=3}^m
			\sum_{\ell=j-3}^j\|Ae^\ell\|^2
			\le\frac{788}{81}\nu\dt
			\sum_{\ell=0}^m\|Ae^\ell\|^2.
		\end{aligned}
		\]
		
		Using the definition of~\eqref{eq:X} together with~\eqref{eq:Q-equiv}, \eqref{eq:F-summed}, and~\eqref{eq:start-velocity}, we obtain
		\begin{equation}\label{eq:X-G-bound}
			\begin{aligned}
				\mathcal X_m
				&\le C\left(
				\mathcal X_2
				+\max_{3\le k\le m}\mathcal F^k
				+\nu\dt\sum_{j=3}^m\|Ae^j\|^2
				\right)\\
				&\le C\left(
				\mathcal X_2+\mathcal F^2
				+\nu\dt\|Ae^2\|^2
				+\frac{\dt}{\nu}
				\sum_{j=3}^m\|\mathcal G^j\|^2
				\right)\\
				&\le C\left(
				C_s\dt^6
				+\frac{\dt}{\nu}
				\sum_{j=3}^m\|\mathcal G^j\|^2
				\right).
			\end{aligned}
		\end{equation}
		
		We now estimate the terms in $\mathcal G^j$.
		Using~\eqref{eq:cons-sum}, \eqref{eq:alpha-bound}, and $u\in C([0,T];D(A))$, we obtain for \(\dt\le1\),
		\begin{equation}\label{eq:G-data-bound}
			\begin{aligned}
				&\dt\sum_{j=3}^m\|\rho^j\|^2
				+\dt\sum_{j=3}^m
				\left\|\alpha^j\left(
				\frac{3}{2\dt}\I[u(t_j)]
				+\nu A\I[u(t_j)]
				\right)\right\|^2\\
				&\quad\le C\dt^6
				+C\dt^7\sum_{j=3}^m\|\I[u(t_j)]\|^2
				+C\nu^2\dt^9
				\sum_{j=3}^m\|A\I[u(t_j)]\|^2\\
				&\quad\le C\dt^6
				+CT(\dt^6+\dt^8)
				\le C\dt^6.
			\end{aligned}
		\end{equation}
		
		For the nonlinear term, applying~\eqref{eq:NLdiff}, \eqref{eq:histstar}, \eqref{eq:histstarsum}, and~\eqref{eq:point-old} gives
		\begin{equation}\label{eq:G-conv-bound}
			\begin{aligned}
				\dt\sum_{j=3}^m\|\mathcal C^j\|^2
				&\le C\dt\sum_{j=3}^m\|e^{*,j}\|_V^2
				+C\max_{3\le j\le m}
				\|e^{*,j}\|_V^2
				\,\dt\sum_{j=3}^m\|Ae^{*,j}\|^2\\
				&\le C\dt\sum_{\ell=0}^{m-1}\|e^\ell\|_V^2
				+C\kappa\dt^6\,\dt
				\sum_{\ell=0}^{m-1}\|Ae^\ell\|^2\\
				&\le C\dt\sum_{\ell=0}^{m-1}\mathcal X_\ell
				+C\kappa\dt^6\mathcal X_{m-1}.
			\end{aligned}
		\end{equation}
		
		Similarly,~\eqref{eq:alpha-bound}, \eqref{eq:histI}, and Poincar\'e's inequality give
		\begin{equation}\label{eq:G-corr-bound}
			\begin{aligned}
				&\dt\sum_{j=3}^m
				\left\|\alpha^j\left(
				\frac{3}{2\dt}\I[e^j]
				+\nu A\I[e^j]
				\right)\right\|^2\\
				&\quad\le
				C\dt^7\sum_{j=3}^m\|\I[e^j]\|^2
				+C\nu^2\dt^9
				\sum_{j=3}^m\|A\I[e^j]\|^2\\
				&\quad\le C\dt^7
				\sum_{j=3}^m\sum_{\ell=j-3}^j\|e^\ell\|_V^2
				+C\dt^8
				\left(
				\nu\dt\sum_{j=3}^m\|A\I[e^j]\|^2
				\right)\\
				&\quad\le C\dt^7
				\sum_{\ell=0}^m\mathcal X_\ell
				+C\dt^8\mathcal X_m.
			\end{aligned}
		\end{equation}
		
		Substituting~\eqref{eq:G-data-bound}--\eqref{eq:G-corr-bound} into~\eqref{eq:X-G-bound} yields
		\begin{equation*}
			\begin{aligned}
				\mathcal X_m
				\le{}a_0\dt^6
				+a_1\dt\sum_{\ell=0}^{m-1}\mathcal X_\ell
				+a_2\kappa\dt^6\mathcal X_{m-1}
				+a_3\dt^7\sum_{\ell=0}^{m}\mathcal X_\ell
				+a_4\dt^8\mathcal X_m,
			\end{aligned}
		\end{equation*}
		where \(a_0,\ldots,a_4>0\) are independent of \(\kappa, m\), and \(\dt\). 
		By~\eqref{eq:X}, we have \(\mathcal X_{m-1}\le\mathcal X_m\). Substituting this into the 
		above inequality and grouping the terms yield
		\begin{equation}\label{eq:X-absorb}
			(1-a_2\kappa\dt^6-a_3\dt^7-a_4\dt^8)\mathcal X_m
			\le a_0\dt^6
			+(a_1+a_3\dt^6)\dt\sum_{\ell=0}^{m-1}\mathcal X_\ell.
		\end{equation}
		
		For sufficiently small \(\dt>0\) satisfying
		\begin{equation}\label{eq:absorb}
			a_2\kappa\dt^6+a_3\dt^7+a_4\dt^8
			\le\frac12,
		\end{equation}
		applying the same derivation leading to~\eqref{eq:X-absorb} yields
		\[
		\mathcal X_k
		\le2a_0\dt^6
		+2(a_1+a_3\dt^6)\dt
		\sum_{\ell=0}^{k-1}\mathcal X_\ell,
		\qquad 3\le k\le m.
		\]
		
		By the definition of~\eqref{eq:X} and the starting accuracy~\eqref{eq:start-velocity},
		\[
		\mathcal X_k\le\mathcal X_2
		\le C_s\dt^6,\qquad 0\le k\le2.
		\]
		
		Therefore, for \(\dt\le1\), we have
		\[
		\mathcal X_k
		\le A_0\dt^6+B_0\dt\sum_{\ell=0}^{k-1}\mathcal X_\ell,
		\qquad 0\le k\le m,
		\]
		where \(A_0=\max\{2a_0,C_s\}\) and \(B_0=2(a_1+a_3)\).
		
		Applying the discrete Gronwall inequality~\cite{HS2023}, we obtain
		\begin{equation}\label{eq:Xclosed}
			\mathcal X_m
			\le A_0e^{B_0T}\dt^6
			=:C_*\dt^6.
		\end{equation}
		
		Choose \(\kappa=2\max\{C_s,C_*\}\), and let \(\dt_0\in(0,1]\) be sufficiently 
		small such that the smallness conditions in Step~2 and~\eqref{eq:absorb} hold 
		for \(0<\dt\le\dt_0\). Then, by~\eqref{eq:Xclosed},
		\[
		\mathcal X_m
		\le C_*\dt^6
		\le\frac{\kappa}{2}\dt^6
		\le\kappa\dt^6,
		\]
		which closes the induction. Consequently, \(\mathcal X_N\le C_*\dt^6\), and 
		\eqref{eq:final-velocity} follows.
		
		Finally, by~\eqref{eq:predictor-filter-relation},
		\[
		\widetilde e^j
		=\I[e^j]
		+\bigl(\I[u(t_j)]-u(t_j)\bigr)
		+\alpha^j\I[u^j],
		\qquad 3\le j\le N.
		\]
		
		By~\eqref{eq:histI}, \eqref{eq:Xclosed}, and $u\in C([0,T];D(A))$,
		\[
		\begin{aligned}
			\max_{3\le j\le N}\|\I[u^j]\|_V
			&\le\max_{3\le j\le N}
			\left(
			\|\I[e^j]\|_V+\|\I[u(t_j)]\|_V
			\right)
			\le C(\mathcal X_N^{1/2}+1)
			\le C,\\
			\nu\dt\sum_{j=3}^N\|A\I[u^j]\|^2
			&\le2\nu\dt\sum_{j=3}^N\|A\I[e^j]\|^2
			+2\nu\dt
			\sum_{j=3}^N\|A\I[u(t_j)]\|^2\\
			&\le C(\mathcal X_N+1)
			\le C.
		\end{aligned}
		\]
		
		Applying Lemma~\ref{lem:consistency} together with~\eqref{eq:histI} and~\eqref{eq:alpha-bound}, we obtain
		\[
		\begin{aligned}
			\max_{3\le j\le N}\|\widetilde e^j\|_V
			&\le C\mathcal X_N^{1/2}
			+C\dt^3
			+C\dt^4
			\max_{3\le j\le N}\|\I[u^j]\|_V\\
			&\le C(\dt^3+\dt^4)
			\le C\dt^3,\\
			\nu\dt\sum_{j=3}^N\|A\widetilde e^j\|^2
			&\le C\nu\dt\sum_{j=3}^N\|A\I[e^j]\|^2
			+C\nu\dt\sum_{j=3}^N
			\|A(\I[u(t_j)]-u(t_j))\|^2\\
			&\quad+C\nu\dt^9
			\sum_{j=3}^N\|A\I[u^j]\|^2\\
			&\le C(\mathcal X_N+\dt^6+\dt^8)
			\le C\dt^6,
		\end{aligned}
		\]
		which together establish the estimate~\eqref{eq:final-predictor}.
		
		\noindent\textit{Step 4. Error estimate for the pressure.}
		Since \(u_t(t)\in H\), it is orthogonal to gradients by~\eqref{eq:orthog}. 
		Testing~\eqref{eq:NS} with \(\nabla q\) for \(q\in Q_1\) yields
		\begin{equation}\label{eq:exact-pressure}
			(\nabla p(t),\nabla q)
			=\bigl(
			f(t)-(u(t)\cdot\nabla)u(t)
			+\nu\Delta u(t),\nabla q
			\bigr).
		\end{equation}

		Subtracting~\eqref{eq:exact-pressure} evaluated at \(t=t_j\) from~\eqref{eq:pressure} 
		and testing with \(q=e_p^j\), we apply Stokes regularity and the unprojected 
		version of~\eqref{eq:NLdiff} to obtain
		\[
		\begin{aligned}
			\|\nabla e_p^j\|^2
			={}&\nu(\Delta e^j,\nabla e_p^j)
			-\bigl(
			(u^j\cdot\nabla)u^j
			-(u(t_j)\cdot\nabla)u(t_j),
			\nabla e_p^j
			\bigr)\\
			\le{}&\left(
			\nu\|\Delta e^j\|
			+\|(u^j\cdot\nabla)u^j
			-(u(t_j)\cdot\nabla)u(t_j)\|
			\right)\|\nabla e_p^j\|\\
			\le{}&C\left(
			\|Ae^j\|+\|Au(t_j)\|\|e^j\|_V
			+\|e^j\|_V\|Ae^j\|
			\right)\|\nabla e_p^j\|\\
			\le{}&C\left(
			\|Ae^j\|+\|e^j\|_V
			+\|e^j\|_V\|Ae^j\|
			\right)\|\nabla e_p^j\|.
		\end{aligned}
		\]
		
		Consequently,
		\begin{equation}\label{eq:pressure-point}
			\|\nabla e_p^j\|
			\le C\left(
			\|Ae^j\|+\|e^j\|_V
			+\|e^j\|_V\|Ae^j\|
			\right),
			\qquad 3\le j\le N.
		\end{equation}
		
		Squaring~\eqref{eq:pressure-point}, multiplying by \(\dt\), and summing over
		\(j=3,\ldots,N\), we apply Poincar\'e's inequality together with the bounds 
		in \eqref{eq:X} and~\eqref{eq:Xclosed} to obtain
		\[
		\begin{aligned}
			\dt\sum_{j=3}^N\|e_p^j\|_{H^1}^2
			&\le C\dt\sum_{j=3}^N\|\nabla e_p^j\|^2\\
			&\le C\dt\sum_{j=3}^N\|Ae^j\|^2
			+C\dt\sum_{j=3}^N\|e^j\|_V^2
			+C\max_{3\le j\le N}\|e^j\|_V^2
			\,\dt\sum_{j=3}^N\|Ae^j\|^2\\
			&\le C\left(
			(1+T)\mathcal X_N+\mathcal X_N^2
			\right)
			\le C(\dt^6+\dt^{12})
			\le C\dt^6.
		\end{aligned}
		\]
		Taking the square root of both sides immediately yields the desired estimate 
		\eqref{eq:final-pressure}, which completes the proof.
	\end{proof}

	\FloatBarrier
	
	\section{Numerical Experiments}\label{sec:numerics}
	All numerical tests use the divergence-free spectral Galerkin basis 
	of Guo and Jiao~\cite{GuoJiao2016}. The starting histories \(u^1\) and \(u^2\) 
	are computed using the two-stage Radau IIA method~\cite{HW1996}.

	\subsection{Convergence test}
	
\begin{figure}
		\includegraphics[width=0.78\textwidth]{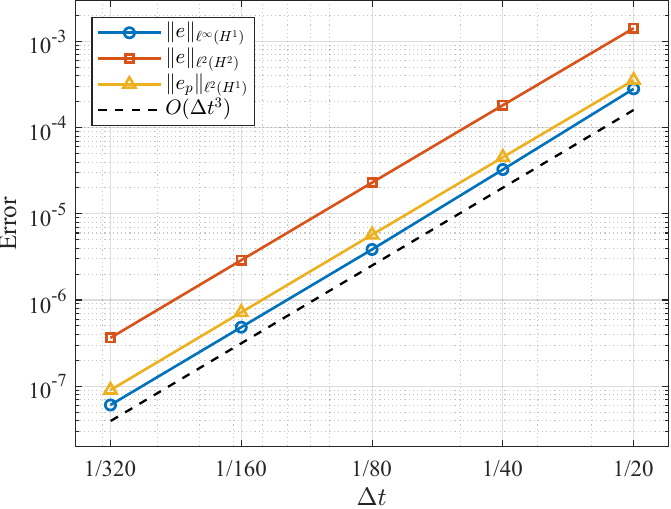}
		\caption{Temporal convergence of the velocity and pressure errors.}
		\label{fig:convergence}
	\end{figure}

	We test the temporal convergence on \(\Omega=(-1,1)^2\) with homogeneous 
	Dirichlet boundary conditions, using the exact solution:
	\begin{align*}
		u_1&=\sin(2\pi y)\sin^2(\pi x)\sin t,\\
		u_2&=-\sin(2\pi x)\sin^2(\pi y)\sin t,\\
		p&=\cos(\pi x)\sin(\pi y)\sin t.
	\end{align*}
	The initial data and forcing term are chosen to match this solution. 
	We set \(\nu=C_0=T=1\), \(M=30\) (with polynomial degree \(M-2\) for the pressure),
	and successively halve the time step from \(\dt=1/20\) to \(1/320\).
	Figure~\ref{fig:convergence} shows third-order temporal convergence
	of the filtered velocity in \(\ell^\infty(H^1)\) and \(\ell^2(H^2)\)
	and of the postprocessed pressure in \(\ell^2(H^1)\).
	
	\subsection{Energy dissipation test}\label{subsec:unforced-test}
	
\begin{figure}
		\includegraphics[width=0.78\textwidth]{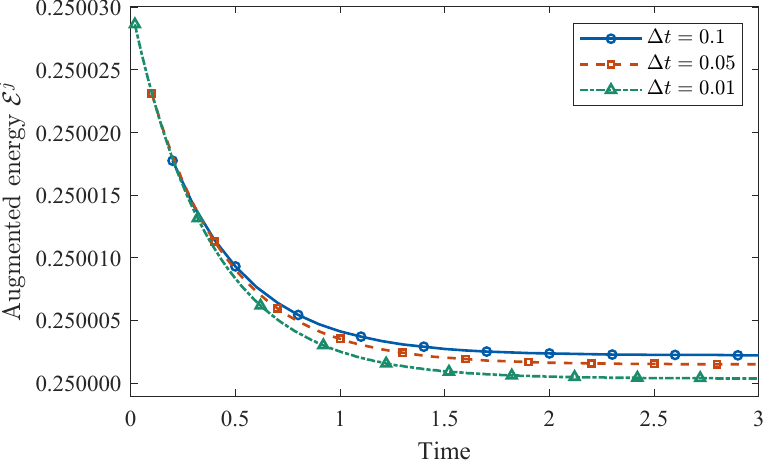}
		\caption{Evolution of the augmented energy \(\Escr^j\) in the unforced test.}
		\label{fig:energy}
	\end{figure}

	We test the unforced Navier--Stokes equations on \(\Omega=(-1,1)^2\) 
	with homogeneous no-slip boundary conditions. We prescribe the initial velocity by
	\[
	u_0=(\partial_y\psi_0,-\partial_x\psi_0),
	\]
	where $\psi_0=\frac1{256}(1-x^2)^2(1-y^2)^2.$
	We set \(\nu=0.1\), \(C_0=1/4\), \(M=16\), \(T=3\), and 
	\(\dt=0.1, 0.05, 0.01\). Figure~\ref{fig:energy} shows the monotone decay of the augmented energy 
	for all tested time steps, confirming the dissipation law~\eqref{eq:accepted-energy-law}.
	
	\FloatBarrier
	\subsection{Cavity flow}\label{subsec:cavity}
	
\begin{figure}
		\includegraphics[width=0.82\textwidth]{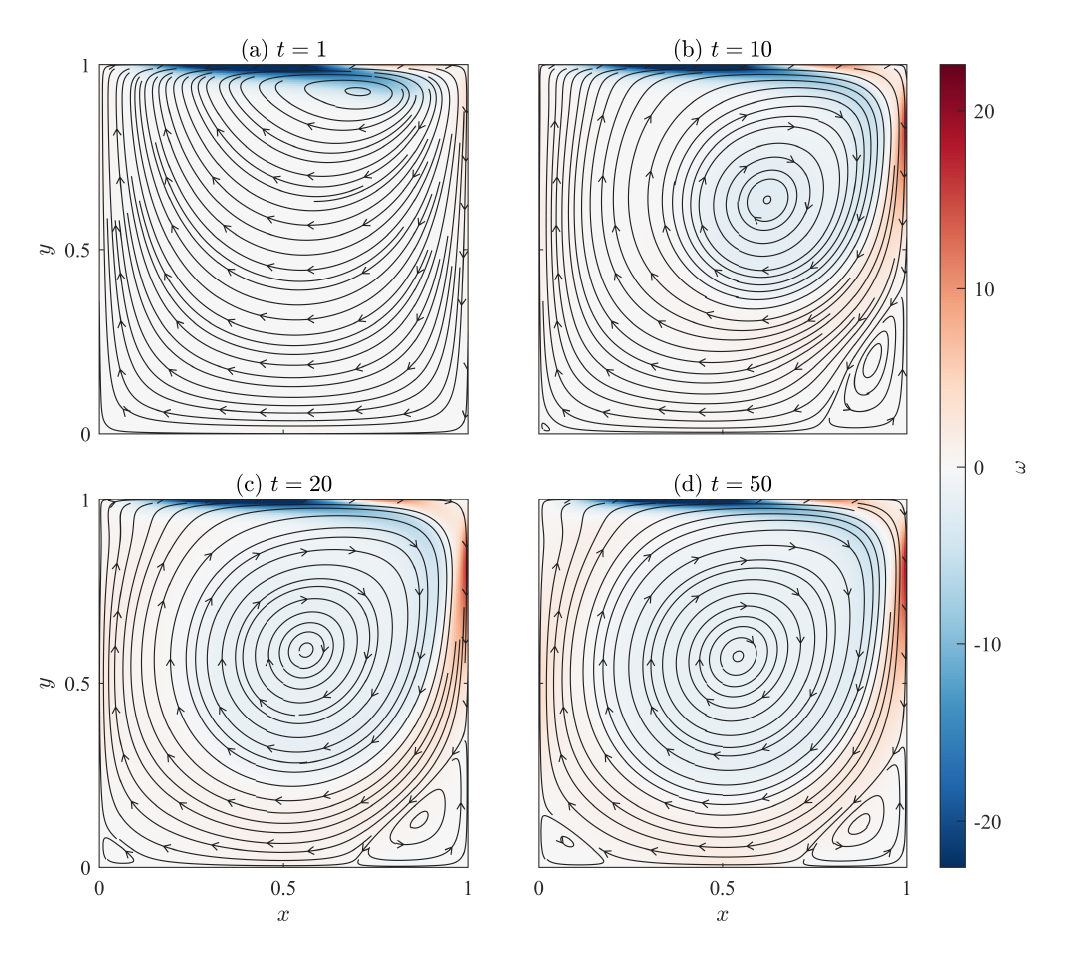}
		\caption{Streamlines and vorticity of the cavity flow at \(\mathrm{Re}=1000\) 
			for \(t=1, 10, 20,\) and \(50\).}
		\label{fig:cavity-flow}
	\end{figure}

	We consider a regularized lid-driven cavity flow on
	\(\Omega_c=(0,1)^2\) at \(\mathrm{Re}=1000\), with \(\nu=1/\mathrm{Re}\), 
	\(M=48\), \(\dt=0.0025\), and \(T=50\). Halving \(\dt\) or increasing \(M\) 
	to \(64\) yields relative \(H^1\) differences below \(3.1\times10^{-6}\). 
	Figure~\ref{fig:cavity-flow} shows the evolution of the primary vortex, 
	whose structure at \(t=50\) closely resembles the steady vortex reported 
	in~\cite{MartinezEsperanca2007}.
	
	\FloatBarrier
	\Needspace{7\baselineskip}
	\section{Conclusions}\label{sec:conclusions}
	
	We have analyzed a time-filtered BDF2--GSAV scheme for the incompressible Navier--Stokes equations with no-slip boundary conditions. In the unforced case, the scheme satisfies an unconditional augmented-energy dissipation law and uniform velocity bounds. Under the assumed regularity of the exact solution and the starting-accuracy condition, we established third-order error estimates for the predictor and numerical velocities, as well as for the postprocessed pressure. Numerical experiments verified the third-order temporal convergence rates, 
	demonstrated unforced augmented-energy dissipation, and successfully 
	simulated the regularized cavity flow.
	
	Fully discrete error estimates and extensions to nonhomogeneous boundary conditions and variable time steps remain topics for future work.
	
	\section*{Declarations}
	The authors used OpenAI Codex to assist with English language editing, manuscript organization, and the preparation of verification and post-processing scripts. The mathematical arguments, computational results, and final manuscript remain the responsibility of the authors.


\begin{thebibliography}{99}
		
		\bibitem{DGGL2020}
		\textsc{V. DeCaria, S. Gottlieb, Z. J. Grant, and W. J. Layton},
		\emph{A general linear method approach to the design and optimization
			of efficient, accurate, and easily implemented time-stepping methods in CFD},
		J. Comput. Phys., 455 (2022), 110927.
		
		\bibitem{GR1986}
		\textsc{V. Girault and P.-A. Raviart},
		\emph{Finite element methods for Navier--Stokes equations: Theory and algorithms},
		vol.~5 of Springer Series in Computational Mathematics,
		Springer, Berlin, 1986.
		
		\bibitem{Guermond2006}
		\textsc{J. L. Guermond, P. Minev, and J. Shen},
		\emph{An overview of projection methods for incompressible flows},
		Comput. Methods Appl. Mech. Engrg., 195 (2006), pp.~6011--6045.
		
		\bibitem{GuoJiao2016}
		\textsc{B.-Y. Guo and Y.-J. Jiao},
		\emph{Spectral method for Navier--Stokes equations with non-slip boundary
			conditions by using divergence-free base functions},
		J. Sci. Comput., 66 (2016), pp.~1077--1101.
		
		\bibitem{GL2018}
		\textsc{A. Guzel and W. Layton},
		\emph{Time filters increase accuracy of the fully implicit method},
	BIT, 58 (2018), pp.~301--315.
		
		\bibitem{HW1996}
		\textsc{E. Hairer and G. Wanner},
		\emph{Solving ordinary differential equations II: Stiff and
			differential-algebraic problems},
		vol.~14 of Springer Series in Computational Mathematics,
		Springer, Berlin, 2nd~ed., 1996.
		
		\bibitem{HS2021}
		\textsc{F. Huang and J. Shen},
		\emph{Stability and error analysis of a class of high-order IMEX schemes
			for Navier--Stokes equations with periodic boundary conditions},
		SIAM J. Numer. Anal., 59 (2021), pp.~2926--2954.
		
		\bibitem{HS2022}
		\textsc{F. Huang and J. Shen},
		\emph{A new class of implicit--explicit BDF$k$ SAV schemes for general
			dissipative systems and their error analysis},
		Comput. Methods Appl. Mech. Engrg., 392 (2022), 114718.
		
		\bibitem{HS2023}
		\textsc{F. Huang and J. Shen},
		\emph{Stability and error analysis of a second-order consistent splitting
			scheme for the Navier--Stokes equations},
		SIAM J. Numer. Anal., 61 (2023), pp.~2408--2433.
		
		\bibitem{HS2026}
		\textsc{F. Huang and J. Shen},
		\emph{Stability and error analysis of a new class of higher-order
			consistent splitting schemes for the Navier--Stokes equations},
		Math. Comp., 95 (2026), pp.~2789--2816.
		
		\bibitem{JiLiao2024}
		\textsc{B. Ji and H.-L. Liao},
		\emph{A unified $L^2$ norm error analysis of SAV-BDF schemes for the
			incompressible Navier--Stokes equations},
		J. Sci. Comput., 100 (2024), 5.
		
		\bibitem{Jiang2025}
		\textsc{M. Jiang, J. Wu, N. Li, and X. Feng},
		\emph{An analysis of second-order SAV-filtered time-stepping finite
			element method for unsteady natural convection problems},
		Commun. Nonlinear Sci. Numer. Simul., 140 (2025), 108365.
		
		\bibitem{LWFL2025}
		\textsc{N. Li, J. Wu, X. Feng, and Y. Li},
		\emph{Pressure correction method with time filter for incompressible
			Navier--Stokes equations},
		Commun. Nonlinear Sci. Numer. Simul., 151 (2025), 109102.
		
		\bibitem{LS2023}
		\textsc{X. Li and J. Shen},
		\emph{Error estimate of a consistent splitting GSAV scheme for the
			Navier--Stokes equations},
		Appl. Numer. Math., 188 (2023), pp.~62--74.
		
		\bibitem{Li2020}
		\textsc{X. Li, J. Shen, and Z. Liu},
		\emph{New SAV-pressure correction methods for the Navier--Stokes equations:
			Stability and error analysis},
		Math. Comp., 91 (2022), pp.~141--167.
		
		\bibitem{MartinezEsperanca2007}
		\textsc{J. de J. Martinez and P. de T. T. Esperan\c{c}a},
		\emph{A Chebyshev collocation spectral method for numerical simulation
			of incompressible flow problems},
		J. Braz. Soc. Mech. Sci. Eng., 29 (2007), pp.~317--328.
		
		\bibitem{NO1981}
		\textsc{O. Nevanlinna and F. Odeh},
		\emph{Multiplier techniques for linear multistep methods},
		Numer. Funct. Anal. Optim., 3 (1981), pp.~377--423.
		
		\bibitem{Prohl1996}
		\textsc{A. Prohl},
		\emph{Projection and quasi-compressibility methods for solving the
			incompressible Navier--Stokes equations},
		Advances in Numerical Mathematics, B. G. Teubner, Stuttgart, 1997.
		
		\bibitem{Shen2019}
		\textsc{J. Shen and J. Xu},
		\emph{Convergence and error analysis for the scalar auxiliary variable
			(SAV) schemes to gradient flows},
		SIAM J. Numer. Anal., 56 (2018), pp.~2895--2912.
		
		\bibitem{SAV2018}
		\textsc{J. Shen, J. Xu, and J. Yang},
		\emph{The scalar auxiliary variable (SAV) approach for gradient flows},
		J. Comput. Phys., 353 (2018), pp.~407--416.
		
		\bibitem{Song2026}
		\textsc{Y. Song, T. Chen, T. Zhang, P. Yue, and X. Yang},
		\emph{Time-filtered second- and third-order accurate in time, fully decoupled
			and unconditionally energy-stable schemes for variable-density phase-field
			model of incompressible two-phase flows},
		Comput. Methods Appl. Mech. Engrg., 457 (2026), 118980.
		
		\bibitem{WHS2022}
		\textsc{K. Wu, F. Huang, and J. Shen},
		\emph{A new class of higher-order decoupled schemes for the incompressible
			Navier--Stokes equations and applications to rotating dynamics},
		J. Comput. Phys., 458 (2022), 111097.
		
		\bibitem{ZH2025}
		\textsc{Y. Zhang and P. Huang},
		\emph{Variable time filter approach for the incompressible
			Navier--Stokes equations based on a scalar auxiliary variable},
		Appl. Comput. Math., 24 (2025), pp.~121--145.
		
	\end{thebibliography}
\end{document}